\documentclass[11pt]{article}
\usepackage[letterpaper,margin=0.85in]{geometry}
\usepackage[T1]{fontenc}
\usepackage{amsmath,amssymb,amsthm,lmodern,microtype}
\usepackage{xurl}
\usepackage[hidelinks]{hyperref}
\newcommand{\R}{\mathbb R}
\newcommand{\Fin}{\mathcal P_f}
\newcommand{\ip}[2]{\langle #1,#2\rangle}
\newcommand{\norm}[1]{\lVert #1\rVert}
\newtheorem{theorem}{Theorem}
\theoremstyle{definition}

\title{A note on non-amenability of Thompson's group $F$\\[3pt]
\large }
\author{Kate Juschenko}
\date{}
\begin{document}
\maketitle
\vspace{-18pt}
This short note provides an explanation of the recent result by OpenAI on non-amenability of Thompson group F. The note was developed primarily through interactions with ChatGPT, Astra. In order to make the exposition short we omit any discussions of the history of amenability of Thompson group F. This note adapts the recursive Hilbert-space argument in
\cite[Section 2]{OpenAI2026} to finite subsets and extensively amenable
actions.
Mikael de la Salle shared another simplification of the proof, in addition to yet another proof by Sang-hyun Kim and Yash Lodha \cite{KimLodha2026}.

\section{Basic definitions and notations}
Let 
$X=\mathbb Z[1/2]\cap[0,1]$, where $\mathbb Z[1/2]$ is the set of dyadic rational numbers.

{\bf Thompson's group $F$} is a group of homeomorphisms of $[0,1]$
that are linear on finitely many intervals, with breaking points of derivatives in $X$, slopes in $2^{\mathbb Z}=\{2^n:n\in\mathbb Z\}$, and multiplication given by composition of homeomorphisms, \cite{CannonFloydParry1996}. The set $X$ is invariant under the action of $F$.

Let a discrete group $G$ act on $Y$.
Write $\Fin(Y)$ for the set of all finite subsets of $Y$, including the
empty set. The induced action is $gE=\{gx:x\in E\}$.

The space $\ell^\infty(Y;\R)$ consists of the bounded real-valued
functions on $Y$, with $\norm{\varphi}_\infty=\sup_{y\in Y}|\varphi(y)|$.

A mean on $Y$ is a linear functional
$M:\ell^\infty(Y;\R)\to\R$ such that $M(1_Y)=1$ and
$M(\varphi)\geq0$ whenever $\varphi\geq0$ pointwise,
and $1_Y$ is the constant function with value $1$.
It is $G$-invariant if
\[
 M\bigl(y\mapsto\varphi(gy)\bigr)=M(\varphi)
 \qquad(g\in G,\ \varphi\in\ell^\infty(Y;\R)).
\]

A group $G$ is {\bf amenable} if there is a mean $\lambda$ on $G$ invariant under left multiplication:
\[
 \lambda\bigl(g\mapsto\varphi(hg)\bigr)=\lambda(\varphi)
 \qquad(h\in G,\ \varphi\in\ell^\infty(G;\R)).
\]

An action of $G$ on $Y$ is {\bf extensively amenable} if there exists a
$G$-invariant mean $M$ on $\Fin(Y)$ that 
\[
M\!\left(1_{\{E\in\Fin(Y):K\subseteq E\}}\right)=1
\qquad\text{for every finite }K\subseteq Y.
\]

An action is {\bf strongly transitive} if any two finite subsets of the same cardinality can be mapped to each other by an element of the group. It is well known that Thompson's group $F$ action on $X$ is such.

Define a {\bf basic dyadic interval} to be $I=[k2^{-r},(k+1)2^{-r}],  r\in\mathbb Z_{\geq0}, 0\leq k<2^r, k\in\mathbb Z$
 
It is \emph{internal} if both endpoints lie strictly between $0$ and $1$,
so $I\subset(0,1)$. 
For intervals $I,J$, the notation $I<J$ means $\max I<\min J$.

For a basic dyadic interval $I=[a,b]$, let
$s_I:[0,1]\to I$ be the increasing affine bijection
$s_I(t)=a+(b-a)t$. For $E\in\Fin(X)$ and a basic dyadic interval $J$, set
\[
 E_I=s_I^{-1}(E\cap I),\qquad I\cdot J=s_I(J).
\]

These operations preserve dyadic points and basic dyadic intervals.
The identity $s_{I\cdot J}=s_I\circ s_J$ gives
\begin{equation}\label{eq:restriction}
 (E_I)_J=E_{I\cdot J},\qquad |E_I|=|E\cap I|.
\end{equation}
If $I$ is internal, $E\cap I$ excludes the original points $0$ and $1$.
Nevertheless, $E_I$ contains $0$ and $1$ precisely when $E$ contains both
endpoints of $I$.

A real Hilbert space $H$ is a complete real inner-product space.
Its inner product and norm are written $\ip{v}{w}$ and
$\norm{v}_H=\sqrt{\ip{v}{v}}$. Its closed unit ball is
$B=\{v\in H:\norm{v}_H\leq1\}$.
A map $f:B\to B$ is $L$-Lipschitz if
$\norm{f(v)-f(w)}_H\leq L\norm{v-w}_H$ for all $v,w\in B$.

\section{The proof}

\begin{theorem}\label{thm:main}
The action $F\curvearrowright X=\mathbb Z[1/2]\cap[0,1]$ is not
extensively amenable. Consequently, $F$ is nonamenable.
\end{theorem}
\begin{proof}
Suppose the action is extensively amenable, and let $M$ be an
$F$-invariant mean on $\Fin(X)$ satisfying the condition in that definition.

By the Benyamini--Sternfeld theorem
\cite[Theorem, part (3), p.~439]{BenyaminiSternfeld1983}, choose an
infinite-dimensional real Hilbert space $H$, its closed unit ball $B$,
an $L$-Lipschitz map $f:B\to B$, with $L>0$, and $\delta>0$ such that
\begin{equation}\label{eq:displaced}
 \norm{f(v)-v}_H\geq\delta\qquad(v\in B).
\end{equation}
Choose an integer $D>\max\{1,4L^2/\delta^2\}$. Choose internal basic intervals $I_1<\cdots<I_D$. Call $I_i$ a parent and $I_i\cdot I_j$ one of its children.

Define $c:\Fin(X)\to B$ by induction on $|E|$:
\begin{equation}\label{eq:color}
 c(E)=
 \begin{cases}
 f\!\left(\displaystyle\frac1D\sum_{j=1}^D c(E_{I_j})\right),
     &\{0,1\}\subseteq E,\\[3pt]
 0,&\text{otherwise}.
 \end{cases}
\end{equation}
\emph{Example.} If $|E|=1$, for instance $E=\{0\}$ or $E=\{1\}$, then $c(E)=0$.

Since the intervals are internal and \eqref{eq:restriction} holds, we have
$|E_{I_j}|=|E\cap I_j|\leq |E|-2$ when $\{0,1\}\subseteq E$.
Thus we can define $c$ by induction on $|E|$.

For every internal basic interval $I$, put $Z_I(E)=c(E_I)$.
The strong transitivity of Thompson group F action on $X$ implies, in particular, that given internal basic dyadic intervals
\[
I_1<I_2,\qquad J_1<J_2,
\]
there exists $h\in F$ mapping $I_1$ affinely onto $J_1$ and
$I_2$ affinely onto $J_2$.

Observe that if $h$ maps $I$ affinely onto $I'$ and $E\in\Fin(X)$, then
\[
 \begin{aligned}
 (hE)_{I'}&=s_{I'}^{-1}\bigl(h(E\cap I)\bigr)
 =s_I^{-1}(E\cap I)=E_I,\\
 c(E_I)&=c\bigl((hE)_{I'}\bigr),\qquad Z_{I'}(hE)=Z_I(E).
 \end{aligned}
\]

The function $E\mapsto\norm{Z_I(E)}_H^2$ belongs to $\ell^\infty(\Fin(X);\R)$.
The single-interval case and invariance of $M$ show that
$M(E\mapsto\norm{Z_I(E)}_H^2)$ is independent of $I$; call it $\beta$.
Define
\[
 \alpha=M\bigl(E\mapsto\ip{Z_I(E)}{Z_J(E)}\bigr)
 \qquad\text{for a pair }I<J.
\]

From now on, arguments $E$ are suppressed. In particular,
$M(\norm{Z_I}_H^2)$ means $M(E\mapsto\norm{Z_I(E)}_H^2)$.
We have
\begin{equation}\label{eq:correlations}
 M(\norm{Z_I}_H^2)=\beta,\qquad
 M(\ip{Z_I}{Z_J})=\alpha\quad\text{if $I,J$ have a positive gap}.
\end{equation}

Define the $B$-valued functions
\[
 u(E)=\frac1D\sum_{k=1}^D Z_{I_k}(E),\qquad
 z_i(E)=\frac1D\sum_{j=1}^D Z_{I_i\cdot I_j}(E).
\]
Let $K$ be the finite set of endpoints of all the parents.
By the definition of extensive amenability,
$\mathcal A=\{E\in\Fin(X):K\subseteq E\}$ has mean one.
For $E\in\mathcal A$, each $E_{I_i}$ contains $0,1$.
Equations~\eqref{eq:restriction} and \eqref{eq:color} therefore give
\begin{equation}\label{eq:recursion}
 Z_{I_i}=f(z_i),\qquad u=\frac1D\sum_{i=1}^D f(z_i)
 \quad\text{on }\mathcal A.
\end{equation}

Expanding the squared norm, using $M(\norm{Z_I}_H^2)=\beta$ and
$M(\ip{Z_I}{Z_J}_H)=\alpha$ for separated intervals $I,J$, and
cancelling the corresponding terms, we obtain the first equality in the
following formula:
\[
\begin{aligned}
M(\|z_i-u\|_H^2)
&=\frac{1}{D^2}\sum_{j=1}^{D}
  M\!\left(\|Z_{I_i\cdot I_j}-Z_{I_i}\|_H^2\right) \leq\frac{4}{D}.
\end{aligned}
\]

For every $E$, uniform displacement gives
$\norm{u-f(u)}_H^2\geq\delta^2$.
Since on $\mathcal A$ \eqref{eq:recursion} holds, we have
\begin{align*}
 \left\|\frac1D\sum_{i=1}^D\bigl(f(z_i)-f(u)\bigr)\right\|_H^2
 &\leq\frac1D\sum_{i=1}^D\norm{f(z_i)-f(u)}_H^2
 \leq\frac{L^2}{D}\sum_{i=1}^D\norm{z_i-u}_H^2.
\end{align*}

Since $M (1_\mathcal A)=1$, bounded scalar functions supported on $\mathcal A^c$ have mean zero, thus 
\[
 \delta^2
 \leq M(\norm{u-f(u)}_H^2)
 \leq\frac{L^2}{D}\sum_{i=1}^D M(\norm{z_i-u}_H^2)
 \leq\frac{4L^2}{D}<\delta^2,
\]
which is a contradiction.

Since every action of an amenable group is extensively amenable
\cite[Lemma 2.1]{JuschenkoEtAl2018}, we obtain that $F$ is nonamenable.
\end{proof}

\end{document}